\documentclass{amsart}   	
\usepackage{amssymb,amsthm}
\usepackage{amsthm}
\usepackage{graphicx}
\usepackage{verbatim}
\usepackage{enumitem}
\usepackage{tikz}
\usepackage{tikz-cd}
\usetikzlibrary{calc}
\usetikzlibrary{decorations.pathmorphing}
\usepackage{xcolor}
\usepackage{hyperref}
\usepackage{adjustbox}
\usepackage{mathtools}
\usepackage[all]{xy}

\tikzset{curve/.style={settings={#1},to path={(\tikztostart)
    .. controls ($(\tikztostart)!\pv{pos}!(\tikztotarget)!\pv{height}!270:(\tikztotarget)$)
    and ($(\tikztostart)!1-\pv{pos}!(\tikztotarget)!\pv{height}!270:(\tikztotarget)$)
    .. (\tikztotarget)\tikztonodes}},
    settings/.code={\tikzset{quiver/.cd,#1}
        \def\pv##1{\pgfkeysvalueof{/tikz/quiver/##1}}},
    quiver/.cd,pos/.initial=0.35,height/.initial=0}

\tikzset{tail reversed/.code={\pgfslambdarrowsstart{tikzcd to}}}
\tikzset{2tail/.code={\pgfslambdarrowsstart{Implies[reversed]}}}
\tikzset{2tail reversed/.code={\pgfslambdarrowsstart{Implies}}}
\tikzset{no body/.style={/tikz/dash pattern=on 0 off 1mm}}

\graphicspath{ {./images/} }

\newtheorem{theorem}{Theorem}[section]
\newtheorem{proposition}[theorem]{Proposition}
\newtheorem{lemma}[theorem]{Lemma}
\newtheorem{corollary}[theorem]{Corollary}

\theoremstyle{definition}

\newtheorem{remark}[theorem]{Remark}

\newcommand{\uxa}{\ensuremath{(\underline{X},\underline{A})}}

\newcommand{\caa}{\ensuremath{(\underline{CA},\underline{A})}}

\newcommand{\cyy}{\ensuremath{(\underline{CY},\underline{Y})}}

\newcommand{\link}{\ensuremath{\mbox{link}}} 

\newcommand{\zk}{\ensuremath{\mathcal{Z}_{K}}}

\newcommand{\qqed}{\hfill\Box}
\usepackage[utf8]{inputenc}

\title{Good exponential growth for free loop spaces of polyhedral products}
\author{Lewis Stanton}
\address{Department of Mathematics, Stockholm University, SE-106 91 Stockholm, Sweden}
\email{lewis.stanton@math.su.se}

\begin{document}

\begin{abstract}
We establish good exponential growth in the rational homology of the free loop spaces of a broad class of rationally hyperbolic polyhedral
products. As an application, we obtain lower bounds on the exponential growth
rate of the number of geometrically distinct closed geodesics on
moment-angle manifolds and their partial quotients. In particular,
we give explicit bounds when the underlying simplicial complex is a triangulation of $S^1$ or a flag triangulation of $S^2$.
\end{abstract}

\maketitle

\section{Introduction}\label{sec:intro}

Let $X$ be a simply connected finite CW-complex, let $\mathcal{L}X=\operatorname{Map}(S^1,X)$
be its free loop space and let $\Omega X=\operatorname{Map}_*(S^1,X)$ be its based loop space. Vigu\'e-Poirrier \cite{VP} conjectured that if
$H_*(\Omega X;\mathbb{Q})$ grows exponentially then so does
$H_*(\mathcal{L}X;\mathbb{Q})$. This was recently shown to hold in \cite{GHLL}. If $X$ is a closed manifold, the positive
solution to the conjecture together with a theorem of Gromoll and Meyer
\cite{GM} implies that, in this case, for any Riemannian metric on $X$
there are infinitely many geometrically distinct closed geodesics.
F\'elix, Halperin and Thomas \cite{FHT1} introduced a refinement of
exponential growth, called good exponential growth, which requires
that $H_*(\mathcal{L}X;\mathbb{Q})$ grows exponentially in a controlled
manner and that its exponential growth rate coincides with that of
$H_*(\Omega X;\mathbb{Q})$. In this paper, we show that the free loop
spaces of large families of polyhedral products have good exponential
growth. As an application, we obtain explicit lower bounds on the
exponential growth rate of the number of geometrically distinct closed
geodesics on moment-angle manifolds and their partial quotients equipped with
generic Riemannian metrics.

Let $V=\{V_i\}_{i\geq 0}$ be a graded vector space of finite type
and let $r_n=\sum_{i=0}^n\dim V_i$. We say that $V$ has
\emph{exponential growth} if there exist constants
$1<c<C<\infty$ such that $c^n\leq r_n\leq C^n$ for all sufficiently
large $n$. To measure the rate of exponential
growth, define the \emph{log index} of $V$ by
\[
    \mathrm{logind}(V)=
    \limsup_{n\to\infty}\frac{\log(\dim V_n)}{n},
\]
where $\log(0)=-\infty$. In particular, if $V$ has exponential growth then
$0<\mathrm{logind}(V)<\infty$. Following F\'elix, Halperin and
Thomas \cite{FHT1}, we say that $V$ has \emph{controlled exponential
growth} if $0<\mathrm{logind}(V)<\infty$ and, for each $\lambda>1$,
there exists a sequence of positive integers
$n_1<n_2<\cdots$ such that $n_{i+1}<\lambda n_i$ for each $i$ and
\[
    \lim_{i\to\infty}\frac{\log(\dim V_{n_i})}{n_i}
    =\mathrm{logind}(V).
\]

Let $X$ be a simply connected space with rational homology of
finite type. We say that $\mathcal{L}X$ has \emph{good exponential
growth} if $H_*(\mathcal{L}X;\mathbb{Q})$ has controlled exponential
growth and its log index equals that of $H_*(\Omega X;\mathbb{Q})$.

F\'elix, Halperin and Thomas \cite{FHT1,FHT2} established good
exponential growth for several families of spaces, including finite
wedges of at least two simply connected spheres and, under certain
conditions, connected sums of manifolds. They also gave conditions
under which the free loop space of the total space of a homotopy
fibration has good exponential growth if and only if the free loop
space of the fibre does. Taking a different approach, Huang and
Theriault \cite{HT} gave conditions for good exponential growth
in the context of homotopy cofibrations. As an
application, they obtained good exponential growth for a family of
$n$-dimensional Poincar\'e Duality complexes whose $(n-1)$-skeleta
are rationally homotopy equivalent to wedges of spheres.

In this paper we investigate good exponential growth in the context
of polyhedral products. Polyhedral products arise in many areas of
mathematics, including algebraic topology, combinatorics, toric
geometry and geometric group theory (see \cite{BBC} for a survey).
Let $K$ be a simplicial complex on $[m]:=\{1,\cdots,m\}$ and let
$\{(X_i,A_i)\}_{i=1}^m$ be a sequence of pointed CW-pairs.
For each simplex $\sigma\in K$, let
\[
    \uxa^\sigma=\prod_{i=1}^m Y_i,\qquad
    Y_i=
    \begin{cases}
        X_i & \text{if } i\in\sigma\\
        A_i & \text{if } i\notin\sigma.
    \end{cases}
\]
The \emph{polyhedral product} determined by $\uxa$ and $K$ is
the subspace
\[
    \uxa^K=\bigcup_{\sigma\in K}\uxa^\sigma
    \subseteq\prod_{i=1}^m X_i.
\]
We give a condition for good exponential growth of free loop spaces of
polyhedral products in terms of the exponential growth of their based loop
homologies. A simply connected CW-complex $X$ of rational finite type is \emph{rationally elliptic} if $\pi_*(X)\otimes\mathbb{Q}$ is finite
dimensional and \emph{rationally hyperbolic} otherwise. In the latter
case, if $X$ is finite, both $\pi_*(X)\otimes\mathbb{Q}$ and $H_*(\Omega X;\mathbb{Q})$
grow exponentially. We say that a space is \emph{rationally non-trivial} if its reduced rational homology is non-zero. Our main result is the
following.

\begin{theorem}\label{MainTheorem}
    Let $K$ be a simplicial complex on $[m]$ and
    let $\{(X_i,A_i)\}_{i=1}^m$ be a sequence of pointed
    CW-pairs of rational finite type where each $X_i$ is simply connected and each $A_i$
    is path-connected. Suppose that each $X_i$ is rationally elliptic, the rational homology Poincar\'e series of each $A_i$ has radius of convergence at least $1$, and the homotopy fibre of each inclusion
    $A_i\longrightarrow X_i$ is rationally non-trivial. If $0<\mathrm{logind}(\pi_*(\uxa^K)\otimes\mathbb{Q})<\infty$, then $\mathcal{L}\uxa^K$ has good exponential growth.
\end{theorem}

 If each $(X_i,A_i)$ is a finite CW-pair, the condition on the Poincar\'e series of $A_i$ is automatic and the log index condition holds whenever $\uxa^K$ is rationally hyperbolic.
 
Hao, Sun and Theriault \cite[Theorem 1.2]{HST} gave a criterion for determining when the polyhedral products in
Theorem~\ref{MainTheorem} with finite CW-pairs are rationally hyperbolic in terms of the
combinatorics of $K$ and the rational homotopy types of the homotopy fibres
of the inclusions $A_i\longrightarrow X_i$.

Recently, necessary and sufficient conditions for good exponential growth were established in \cite{GHLL}. In particular, it was shown that the free loop space of any simply connected, rationally hyperbolic finite $CW$-complex has good exponential growth. Theorem \ref{MainTheorem} provides easily checkable conditions for good exponential growth in the context of polyhedral products, without requiring the polyhedral product to be finite. We can also apply the method developed to explicitly calculate the exponential growth rate in certain examples.

An important family of polyhedral products to which
Theorem~\ref{MainTheorem} applies is that of moment-angle
complexes, defined by $\zk=(D^2,S^1)^K$. Bahri, Bendersky,
Cohen and Gitler \cite{BBCG} showed that if $\zk$ is rationally
hyperbolic then $H_*(\mathcal{L}\zk;\mathbb{Q})$ grows exponentially.
Theorem~\ref{MainTheorem} refines their result by showing that,
in this case, $\mathcal{L}\zk$ has good exponential growth.

If $K$ is a polytopal $(n-1)$-sphere on $[m]$, that is, the boundary of a simplicial $n$-polytope, then $\zk$
is an $(m+n)$-dimensional closed smooth manifold \cite{BP,P},
referred to as a moment-angle manifold. The coordinatewise action
of $T^m$ on $(D^2)^m$ restricts to an action on $\zk$ which is smooth
with respect to this smooth structure \cite{BP,P}. The quotient
of $\zk$ by a freely acting subtorus of $T^m$ is referred to as a
partial quotient and inherits a smooth structure. In particular, every $2n$-dimensional quasitoric manifold can be realised, up to weakly equivariant
homeomorphism, as a partial quotient $\zk/T^{m-n}$
\cite[Propositions 7.3.6 and 7.3.12]{BP}.

A connection between the growth of the rational homology of
free loop spaces and the number of geometrically distinct closed
geodesics was established by Gromov \cite{G} and refined by
Ballmann and Ziller \cite{BZ}. In particular, if $(M,g)$ is a
simply connected closed Riemannian manifold and $N_g(t)$ is the
number of geometrically distinct closed geodesics on $M$ of
length at most $t$, then for a generic metric $g$ there are
constants $C_g,\beta_g>0$ such that
\[
    N_g(t)\geq C_g\max_{i\leq\beta_gt}
    \dim H_i(\mathcal{L}M;\mathbb{Q})
\]
for all sufficiently large $t$. Using a formula for the
Poincar\'e series of the loop homology of polyhedral products
obtained by the author and Vylegzhanin \cite{SV}, we combine
this inequality with Theorem~\ref{MainTheorem} to obtain a lower
bound on the exponential growth rate of $N_g(t)$ in terms of
the combinatorics of $K$.

In Section~\ref{sec:applications} we show that if $K$ is a polytopal
sphere which is not a join of boundaries of simplices and $M$ is
either $\zk$ or a partial quotient of $\zk$, then $\mathcal{L}M$
has good exponential growth. Moreover, letting $\rho_K$ be the
radius of convergence of the Poincar\'e series of the rational loop
homology of $\zk$, in this case $\rho_K\in(0,1)$ and for a generic
metric $g$ on $M$ there is a constant $\beta_g>0$ such that
\[
    \liminf_{t\to\infty}\frac{\log N_g(t)}{t}
    \geq-\beta_g\log(\rho_K).
\]

In particular, we calculate $\rho_K$ explicitly when $K$ is
a triangulation of $S^1$ or a flag triangulation of $S^2$.
This gives explicit lower bounds on the exponential growth
rate of the number of geometrically distinct closed geodesics
on rationally hyperbolic $4$-dimensional quasitoric manifolds and
on rationally hyperbolic $6$-dimensional quasitoric manifolds
associated with flag complexes.

In Section~\ref{sec:prelim} we collect the results needed concerning log indices and
Poincar\'e series. In Section~\ref{sec:growth} we compare the Poincar\'e series of
the rational loop homologies of polyhedral products associated with
$K$ and its full subcomplexes, and use this to prove
Theorem~\ref{MainTheorem}. Section~\ref{sec:applications} is devoted to the applications
to closed geodesics.

The author would like to thank Briony Eldridge for useful feedback on a draft of this paper. The author was supported by EPSRC grant EP/Z534894/1 during the course of this work.

\textbf{AI declaration:} An initial proof of the main result was obtained without the use of AI. During a subsequent review of the manuscript with the assistance of AI, several simplifications to the calculations were identified and
incorporated into Section~\ref{sec:growth}, which preserved the original strategy
of the proof. AI was also used to assist with finding references.

\section{Preliminary results}\label{sec:prelim}

In this section we collect some results concerning good exponential
growth and log indices, and recall some properties of polyhedral
products that will be needed.

\subsection{Good exponential growth}

A key ingredient in the proof of Theorem~\ref{MainTheorem} is the
following result of F\'elix, Halperin and Thomas
\cite[Theorem 3]{FHT1}. For convenience, write
$\mathrm{logind}(\pi_*(X))$ for
$\mathrm{logind}(\pi_*(X)\otimes\mathbb{Q})$.

\begin{theorem}\label{FHTFibration}
    Let $F\longrightarrow E\longrightarrow B$ be a homotopy
    fibration of simply connected spaces with rational homology
    of finite type. If
    $\mathrm{logind}(\pi_*(B))<\mathrm{logind}(\pi_*(E))$
    then $\mathcal{L}E$ has good exponential growth if and
    only if $\mathcal{L}F$ does. In this case,
    \[
        \mathrm{logind}(H_*(\mathcal{L}E;\mathbb{Q}))
        =
        \mathrm{logind}(H_*(\mathcal{L}F;\mathbb{Q})).
    \]
    $\qqed$
\end{theorem}

We will apply Theorem~\ref{FHTFibration} to certain homotopy
fibrations arising from polyhedral products in which the homotopy
fibre is a suspension. As a simply connected suspension is
rationally homotopy equivalent to a wedge of spheres, the
following result from \cite[Theorem 1]{FHT1} will be useful.

\begin{theorem}\label{FHTWedge}
    Let $X$ be a simply connected wedge of spheres of finite
    type and suppose that $\mathrm{logind}(H_*(\Omega X;\mathbb{Q}))$
    is positive and finite. Then $\mathcal{L}X$ has good exponential growth. $\qqed$
\end{theorem}

\subsection{Log indices and Poincar\'e series}

We recall a well-known relationship between the log index of a
graded vector space and the radius of convergence of its Poincar\'e
series. Let $\mathbf{k}$ be a field and let
$V=\{V_i\}_{i\geq 0}$ be a graded $\mathbf{k}$-vector space of
finite type. Let
$P_V(t)=\sum_{i\geq 0}(\dim_{\mathbf{k}} V_i)t^i$ be its
Poincar\'e series and let $\rho_V$ be its radius of convergence.
For a space $X$, write $P_X(t)=P_{H_*(X;\mathbb{Q})}(t)$ and
$\widetilde{P}_X(t)=P_{\widetilde{H}_*(X;\mathbb{Q})}(t)$.
More generally, for coefficients in a field $\mathbf{k}$, write
$P_{X,\mathbf{k}}(t)$ and $\widetilde{P}_{X,\mathbf{k}}(t)$.

\begin{lemma}\label{LogIndexRadius}
    There is an equality $\mathrm{logind}(V)=-\log(\rho_V)$.
\end{lemma}

\begin{proof}
    By the Cauchy--Hadamard formula,
    $\rho_V^{-1}=\limsup_{n\to\infty}(\dim V_n)^{1/n}$.
    Taking logarithms, we obtain that
    \[
        -\log(\rho_V)
        =\limsup_{n\to\infty}\frac{\log(\dim V_n)}{n}
        =\mathrm{logind}(V).
    \]
\end{proof}

In particular, $\rho_V\in(0,1)$ if and only if
$\mathrm{logind}(V)\in(0,\infty)$. An immediate consequence
of Lemma~\ref{LogIndexRadius} is the following.

\begin{lemma}\label{LogIndexProducts}
    Let $V$ and $W$ be graded vector spaces of finite type over
    a common field. Then:
    \begin{enumerate}[label=(\alph*)]
        \item $\mathrm{logind}(V\oplus W)
        =\max\{\mathrm{logind}(V),\mathrm{logind}(W)\}$;
        \item if $V$ and $W$ are non-zero then $\mathrm{logind}(V\otimes W)
        =\max\{\mathrm{logind}(V),\mathrm{logind}(W)\}$.
    \end{enumerate}
\end{lemma}

\begin{proof}
    Observe that $P_{V\oplus W}(t)=P_V(t)+P_W(t)$ and
    $P_{V\otimes W}(t)=P_V(t)P_W(t)$. As the series have non-negative coefficients, the sum has radius of
    convergence $\min\{\rho_V,\rho_W\}$, as does the product when both
    series are non-zero.
    The lemma therefore follows from Lemma~\ref{LogIndexRadius}.
\end{proof}

We next collect some properties of the log indices of the rational
homotopy groups and of the rational homologies of the based and free
loop spaces of a space $X$.

\begin{lemma}\label{LogIndices}
    Let $X$ be a simply connected space with rational homology of
    finite type. Then:
    \begin{enumerate}[label=(\alph*)]
        \item $\mathrm{logind}(\pi_*(X))\leq
        \mathrm{logind}(H_*(\Omega X;\mathbb{Q}))\leq
        \max\{0,\mathrm{logind}(\pi_*(X))\}$;
        \item if either log index in (a) is positive and finite, then
        \[
            \mathrm{logind}(H_*(\mathcal{L}X;\mathbb{Q}))
            \leq\mathrm{logind}(H_*(\Omega X;\mathbb{Q}))
            =\mathrm{logind}(\pi_*(X));
        \]
        \item if $X$ is a finite CW-complex then
        $\mathrm{logind}(H_*(\Omega X;\mathbb{Q}))<\infty$.
        If, in addition, $X$ is rationally hyperbolic then
        $\mathrm{logind}(\pi_*(X))\in(0,\infty)$.
    \end{enumerate}
\end{lemma}

\begin{proof}
    Let $L=\pi_*(\Omega X)\otimes\mathbb{Q}$. By the Milnor--Moore
    theorem, $H_*(\Omega X;\mathbb{Q})\cong UL$, where $UL$ is the
    universal enveloping algebra of $L$. If $L$ is infinite dimensional,
    part (a) follows from \cite[Lemma 4]{FHT1}. If $L$ is finite
    dimensional, $\mathrm{logind}(L)=-\infty$ and by the
    Poincar\'e--Birkhoff--Witt theorem $UL$ has at most polynomial
    growth, proving part (a). Part (b) follows from (a) and
    \cite[Equation (4)]{FHT1}. Part (c) follows from
    \cite[Corollary 3.2]{HT} and the rational elliptic--hyperbolic
    dichotomy \cite{FHT3}.
\end{proof}

In particular, by Lemmas~\ref{LogIndexRadius} and~\ref{LogIndices},
if $X$ is a simply connected rationally hyperbolic finite CW-complex
then the radius of convergence of $P_{\Omega X}(t)$ is in $(0,1)$.

We next consider good exponential growth for products.

\begin{lemma}\label{GoodGrowthProduct}
    Let $X$ and $Y$ be simply connected spaces with rational
    homology of finite type. Suppose that $\mathcal{L}X$ has
    good exponential growth and
    \[
        \mathrm{logind}(\pi_*(Y))\leq\mathrm{logind}(\pi_*(X)).
    \]
    Then $\mathcal{L}(X\times Y)$ has good exponential growth and
    \[
        \mathrm{logind}(H_*(\mathcal{L}(X\times Y);\mathbb{Q}))
        =
        \mathrm{logind}(H_*(\mathcal{L}X;\mathbb{Q})).
    \]
\end{lemma}

\begin{proof}
    Let $\alpha=\mathrm{logind}(\pi_*(X))$. By
    Lemma~\ref{LogIndices} (b), $\alpha\in(0,\infty)$.
    As $\pi_*(X\times Y)\cong\pi_*(X)\oplus\pi_*(Y)$, by
    Lemma~\ref{LogIndexProducts} (a) and the hypothesis on $Y$,
    $\mathrm{logind}(\pi_*(X\times Y))=\alpha$.
    As $\mathcal{L}(X\times Y)\cong\mathcal{L}X\times\mathcal{L}Y$,
    $\mathcal{L}X$ is a retract of $\mathcal{L}(X\times Y)$. Thus, by
    Lemma~\ref{LogIndices} (b),
    \[
        \alpha\leq\mathrm{logind}(H_*(\mathcal{L}(X\times Y);\mathbb{Q}))
        \leq\mathrm{logind}(\pi_*(X\times Y))=\alpha.
    \]
    Therefore $\mathcal{L}(X\times Y)$ has good exponential growth
    and the asserted equality holds.
\end{proof}

\subsection{Polyhedral products}

We begin by recalling a formula for the Poincar\'e series of the
loop homology of polyhedral products of the form $\caa^K$, where
$CA_i$ is the cone on $A_i$. For a subset $J\subseteq [m]$,
let $K_J$ be the full subcomplex of $K$ on the vertex set $J$,
that is, $K_J$ consists of those simplices of $K$ whose vertices
are all in $J$. A minimal missing face of $K$ is a subset
$\sigma\subseteq[m]$ such that $\sigma\notin K$ but every proper
subset of $\sigma$ is in $K$. A simplicial complex is \emph{flag}
if each of its minimal missing faces has two vertices.

The following is a combination of two results of the author and
Vylegzhanin \cite[Theorem 6.21 and Proposition 4.9]{SV}. 

\begin{theorem}\label{PPSeries}
    Let $K$ be a simplicial complex on $[m]$,
    let $A_1,\ldots,A_m$ be path-connected pointed CW-complexes
    of finite type over a field $\mathbf{k}$. Then there
    are polynomials $Q_{K_J,\mathbf{k}}(t)\in\mathbb{Z}[t]$,
    depending only on $K_J$ and the characteristic of
    $\mathbf{k}$, such that
    \[
        \frac{1}{P_{\Omega\caa^K,\mathbf{k}}(t)}
        =
        \sum_{J\subseteq[m]}
        Q_{K_J,\mathbf{k}}(t)
        \prod_{j\in J}
        \widetilde{P}_{A_j,\mathbf{k}}(t).
    \]
    Moreover, if $K$ is a flag complex, then
    $Q_{K_J,\mathbf{k}}(t)=1-\chi(K_J)$ for each
    $J\subseteq[m]$. $\qqed$
\end{theorem}

A consequence of Theorem~\ref{PPSeries} is the following result
concerning the behaviour of $P_{\Omega\cyy^K}(t)$ at its radius of
convergence.

\begin{lemma}\label{DivergenceAtRadius}
    Let $K$ be a simplicial complex on $[m]$
    and let $Y_1,\ldots,Y_m$ be pointed, path-connected
    CW-complexes of rational finite type. Suppose that the radius
    of convergence of $\widetilde{P}_{Y_i}(t)$ is at least $1$
    for $1\leq i\leq m$. If the radius of convergence $\rho_K$
    of $P_{\Omega\cyy^K}(t)$ is in $(0,1)$, then
    \[
        \lim_{t\to\rho_K^-}P_{\Omega\cyy^K}(t)=\infty.
    \]
\end{lemma}

\begin{proof}
    By Theorem~\ref{PPSeries},
    \[
        \frac{1}{P_{\Omega\cyy^K}(t)}
        =\sum_{J\subseteq[m]}Q_{K_J,\mathbb{Q}}(t)
        \prod_{j\in J}\widetilde{P}_{Y_j}(t).
    \]
    As each $Q_{K_J,\mathbb{Q}}(t)$ is a polynomial and each
    $\widetilde{P}_{Y_j}(t)$ converges for $|t|<1$, the
    right-hand side defines an analytic function $D_K(t)$
    on the open unit disc. By Pringsheim's theorem (see \cite[Theorem IV.6]{FS}), as
    $P_{\Omega\cyy^K}(t)$ has non-negative coefficients,
    it has a singularity at $t=\rho_K$. As
    $P_{\Omega\cyy^K}(t)=1/D_K(t)$ for $|t|<\rho_K$,
    it follows that $D_K(\rho_K)=0$. Otherwise $1/D_K(t)$
    would give an analytic continuation of
    $P_{\Omega\cyy^K}(t)$ to a neighbourhood of $\rho_K$.
    As $D_K(t)>0$ for $0\leq t<\rho_K$,
    $P_{\Omega\cyy^K}(t)\to\infty$ as $t\to\rho_K^-$.
\end{proof}

We next consider the effect of taking joins of simplicial
complexes on the log index of a polyhedral product. A simplicial
complex is \emph{join indecomposable} if it cannot be written as
a join of two simplicial complexes on disjoint non-empty vertex sets.

\begin{lemma}\label{LogIndexJoin}
    Let $K=K_1*K_2$ and let $\{(X_i,A_i)\}_{i=1}^m$ be a
    sequence of pointed CW-pairs of rational finite type where each
    $X_i$ is simply connected and each $A_i$ is path-connected. Then
    \[
        \mathrm{logind}(\pi_*(\uxa^K))
        =\max_{j=1,2}\{\mathrm{logind}(\pi_*(\uxa^{K_j}))\}.
    \]
\end{lemma}

\begin{proof}
    As $K=K_1*K_2$, there is a homeomorphism
    $\uxa^K\cong\uxa^{K_1}\times\uxa^{K_2}$. The lemma follows
    from Lemma~\ref{LogIndexProducts} (a).
\end{proof}

Together, Lemmas~\ref{GoodGrowthProduct} and
\ref{LogIndexJoin} imply the following.

\begin{corollary}\label{GoodGrowthJoin}
    Let $K$ and $\uxa$ be as in Lemma~\ref{LogIndexJoin}.
    Suppose that $\mathcal{L}\uxa^{K_1}$ has good exponential
    growth and
    \[
        \mathrm{logind}(\pi_*(\uxa^{K_2}))\leq\mathrm{logind}(\pi_*(\uxa^{K_1})).
    \]
    Then $\mathcal{L}\uxa^K$ has good exponential growth. $\qqed$
\end{corollary}

\section{Good exponential growth for polyhedral products}\label{sec:growth}

In this section we prove Theorem~\ref{MainTheorem}. We first reduce to polyhedral products of the form $\cyy^K$.

\begin{proposition}\label{ReductionToCone}
    Let $K$ and $\uxa$ be as in Theorem~\ref{MainTheorem}
    and suppose $0<\mathrm{logind}(\pi_*(\uxa^K))<\infty$.
    For $1\leq i\leq m$, let $Y_i$ be the homotopy fibre of
    the inclusion $A_i\longrightarrow X_i$. Then
    $\mathcal{L}\uxa^K$ has good exponential growth if and
    only if $\mathcal{L}\cyy^K$ has good exponential growth.
\end{proposition}

\begin{proof}
    By \cite[Theorem 2.1]{HST}, there is a homotopy fibration
    \[
        \cyy^K\longrightarrow\uxa^K\longrightarrow
        \prod_{i=1}^m X_i.
    \]
    As $X_i$ is simply connected and $A_i$ is path-connected,
    $Y_i$ is path-connected and of rational finite type. By
    \cite[Lemma 6.19 and Corollary 6.20]{SV}, the spaces in the
    homotopy fibration are simply connected.
    As each $X_i$ is rationally elliptic and $\mathrm{logind}(\pi_*(\uxa^K))\in(0,\infty)$, by Lemma \ref{LogIndexProducts} (a) we obtain that
    \[
        \mathrm{logind}(\pi_*(\prod_{i=1}^m X_i))
        <
        \mathrm{logind}(\pi_*(\uxa^K)).
    \]
    The proposition therefore follows from
    Theorem~\ref{FHTFibration}.
\end{proof}

By Proposition~\ref{ReductionToCone}, to prove
Theorem~\ref{MainTheorem} it suffices to consider polyhedral
products of the form $\cyy^K$. Moreover, by
Corollary~\ref{GoodGrowthJoin}, it suffices to consider the case
where $K$ is join indecomposable.

The key step is to show that, under the convergence conditions
specified in Lemma~\ref{DivergenceAtRadius} and provided each
$Y_i$ is rationally non-trivial, there is a vertex
$v\in[m]$ such that
\begin{equation}\label{StrictLogIndex}
    \mathrm{logind}(\pi_*(\cyy^{K\setminus v}))<\mathrm{logind}(\pi_*(\cyy^K)).
\end{equation}
By Lemmas~\ref{LogIndexRadius} and~\ref{LogIndices} (a) and (b),
provided $\mathrm{logind}(\pi_*(\cyy^K))\in(0,\infty)$, this is equivalent
to showing that the radius of convergence of $P_{\Omega\cyy^K}(t)$
is strictly less than that of $P_{\Omega\cyy^{K\setminus v}}(t)$.

Let $K_J$ be a full subcomplex of $K$. The projection map
$\prod_{i=1}^m X_i\longrightarrow\prod_{j\in J}X_j$ restricts to a
projection map $\pi_J\colon\uxa^K\longrightarrow\uxa^{K_J}$ which
is a left inverse of the map $\iota_J\colon\uxa^{K_J}\longrightarrow\uxa^K$
induced by the inclusion $K_J\longrightarrow K$. The projection
map $\pi_J$ is natural with respect to inclusions of simplicial complexes. If $J=[m]\setminus\{j\}$,
we refer to $\pi_J$ as the projection map away from $j$.

Let $Y_1,\ldots,Y_m$ be pointed, path-connected CW-complexes of
rational finite type. The starting point for the comparison is a
homotopy fibration relating $\cyy^K$ and $\cyy^{K\setminus v}$.
The following is a special case of two results of Panov and Theriault \cite[Lemma 4.1 and Proposition 4.3]{PT}.

\begin{proposition}\label{VertexFibration}
    Let $v$ be a vertex of $K$ and regard $\link_K(v)$ as a  simplicial complex on $[m]\setminus\{v\}$. Let $B_v^K$ be the homotopy fibre of the
    map $\cyy^{\link_K(v)}\longrightarrow\cyy^{K\setminus v}$
    induced by the inclusion of simplicial complexes.
    Then there is a homotopy fibration
    \[
        B_v^K*Y_v\longrightarrow\cyy^K
        \longrightarrow\cyy^{K\setminus v},
    \]
    which splits after looping to give a homotopy equivalence
    \[
        \Omega\cyy^K\simeq
        \Omega\cyy^{K\setminus v}\times\Omega(B_v^K*Y_v).
    \]
    $\qqed$
\end{proposition}

We use Proposition~\ref{VertexFibration} to relate the Poincar\'e
series of $\Omega\cyy^K$ and $\Omega\cyy^{K\setminus v}$ to the
reduced Poincar\'e series of $B_v^K$.

\begin{lemma}\label{DeletionPoincareSeries}
    Let $K$ be a simplicial complex on $[m]$
    and let $Y_1,\ldots,Y_m$ be pointed, path-connected
    CW-complexes of rational finite type. For a vertex $v$
    of $K$, let $B_v^K$ be as in Proposition~\ref{VertexFibration}.
    Then
    \[
        1-\frac{P_{\Omega\cyy^{K\setminus v}}(t)}
        {P_{\Omega\cyy^K}(t)}
        =
        \widetilde{P}_{Y_v}(t)\widetilde{P}_{B_v^K}(t).
    \]
\end{lemma}

\begin{proof}
    By Proposition~\ref{VertexFibration} and the K\"unneth
    theorem, we obtain that
    \begin{equation}\label{DeletionProductSeries}
        P_{\Omega\cyy^K}(t)
        =
        P_{\Omega\cyy^{K\setminus v}}(t)
        P_{\Omega(B_v^K*Y_v)}(t).
    \end{equation}
    As $\cyy^{\link_K(v)}$ is path-connected and
    $\cyy^{K\setminus v}$ is simply connected, $B_v^K$ is
    path-connected.
    As $B_v^K*Y_v\simeq\Sigma(B_v^K\wedge Y_v)$, by the
    Bott--Samelson theorem \cite{BS} and the reduced K\"unneth theorem,
    \[
        P_{\Omega(B_v^K*Y_v)}(t)
        =\frac{1}{1-\widetilde{P}_{Y_v}(t)\widetilde{P}_{B_v^K}(t)}.
    \]
    The lemma follows by substituting this into~(\ref{DeletionProductSeries})
    and rearranging.
\end{proof}

To make further use of Lemma~\ref{DeletionPoincareSeries},
we require more information about the coefficients of
$\widetilde{P}_{B_v^K}(t)$. We obtain this by relating $B_v^K$ to the minimal missing
faces of $K$ containing $v$.

\begin{lemma}\label{MissingFaceRetraction}
    Let $K$ be a simplicial complex on $[m]$
    and let $v$ be a vertex of $K$. Then the following hold:
    \begin{enumerate}[label=(\alph*)]
        \item if $\sigma$ is a minimal missing face of $K$ containing
        $v$, then there is a homotopy equivalence
        \[
            B_v^{\partial\sigma}\simeq
            \mathop{*}_{i\in\sigma\setminus\{v\}}Y_i;
        \]
        \item for any full subcomplex $L$ of $K$ containing $v$,
        there is a map $i_L\colon B_v^L\longrightarrow B_v^K$
        induced by the inclusion $L\longrightarrow K$ which has a
        left homotopy inverse $r_L\colon B_v^K\longrightarrow B_v^L$ induced by the projection onto the coordinates of $L$;
        \item let $\sigma$ be as in (a), let $j\in\sigma\setminus\{v\}$
        and consider the
        map of homotopy fibrations
        \[
            \begin{tikzcd}[column sep=large,row sep=large]
                B_v^K
                \arrow[r]
                \arrow[d,"p"]
                &
                \cyy^{\link_K(v)}
                \arrow[r]
                \arrow[d]
                &
                \cyy^{K\setminus v}
                \arrow[d]
                \\
                B_v^{K\setminus j}
                \arrow[r]
                &
                \cyy^{\link_{K\setminus j}(v)}
                \arrow[r]
                &
                \cyy^{K\setminus\{v,j\}},
            \end{tikzcd}
        \]
        where the middle and right-hand vertical maps are
        the projection maps away from $j$. Let $G$ be defined by
        the homotopy fibration
        \[
            G\xrightarrow{q}B_v^K\xrightarrow{p}B_v^{K\setminus j}.
        \]
        Then there is a homotopy commutative diagram
        \[
            \begin{tikzcd}[column sep=large]
                & G\arrow[d,"q"]\\
                B_v^{\partial\sigma}\arrow[ur,"\widetilde{i}"]\arrow[r," i_{\partial\sigma}"'] & B_v^K
            \end{tikzcd}
        \]
        where $\widetilde{i}$ has a left homotopy inverse.
    \end{enumerate}
\end{lemma}

\begin{proof}
    To prove part (a), let $\sigma$ be a minimal missing face of $K$
    containing $v$. Then $\link_{\partial\sigma}(v)=\partial(\sigma\setminus\{v\})$
    and $(\partial\sigma)\setminus v=\sigma\setminus\{v\}$.
    By the definition of $B_v^{\partial\sigma}$, there is a
    homotopy fibration
    \[
        B_v^{\partial\sigma}\longrightarrow
        \cyy^{\partial(\sigma\setminus\{v\})}
        \longrightarrow
        \cyy^{\sigma\setminus\{v\}}.
    \]
    As $\sigma\setminus\{v\}$ is a simplex,
    $\cyy^{\sigma\setminus\{v\}}$ is contractible. Thus
    there are homotopy equivalences
    \[
        B_v^{\partial\sigma}\simeq
        \cyy^{\partial(\sigma\setminus\{v\})}
        \simeq
        \mathop{*}_{i\in\sigma\setminus\{v\}}Y_i,
    \]
     where the second equivalence follows from \cite[Proposition 2.3]{GT}. If $\sigma=\{v,j\}$,
    the middle space is $Y_j$ since the link is regarded as a simplicial complex on $\{j\}$.
    This proves part (a).

    In general, if $L$ is a full subcomplex of $K$ containing
    $v$, then $\link_L(v)$ and $L\setminus v$ are full
    subcomplexes of $\link_K(v)$ and $K\setminus v$,
    respectively, on the index set $V(L)\setminus\{v\}$,
    where $V(L)$ denotes the vertex set of $L$. The inclusions
    and projections induce maps of homotopy fibrations
    \[
        \begin{tikzcd}[column sep=large,row sep=large]
            B_v^L
            \arrow[r]
            \arrow[d,"i_L"]
            &
            \cyy^{\link_L(v)}
            \arrow[r]
            \arrow[d,"\iota"]
            &
            \cyy^{L\setminus v}
            \arrow[d,"\iota"]
            \\
            B_v^K
            \arrow[r]
            \arrow[d,"r_L"]
            &
            \cyy^{\link_K(v)}
            \arrow[r]
            \arrow[d,"\pi"]
            &
            \cyy^{K\setminus v}
            \arrow[d,"\pi"]
            \\
            B_v^L
            \arrow[r]
            &
            \cyy^{\link_L(v)}
            \arrow[r]
            &
            \cyy^{L\setminus v}.
        \end{tikzcd}
    \]
    In both the middle and right-hand columns $\pi\circ\iota=1$.
    This implies that $r_L\circ i_L$ is homotopic to the identity, which proves part (b).
    To prove part (c), let $\sigma$ be as in (a), let
    $j\in\sigma\setminus\{v\}$ and let $r=r_{\partial\sigma}$ and
    $i=i_{\partial\sigma}$. By naturality of the inclusion and projection
    maps, we obtain a homotopy commutative diagram
    \[
        \begin{tikzcd}[column sep=large,row sep=large]
            B_v^{\partial\sigma}
            \arrow[r,"i"]
            \arrow[d]
            &
            B_v^K
            \arrow[d,"p"]
            \\
            B_v^{\sigma\setminus\{j\}}
            \arrow[r]
            &
            B_v^{K\setminus j}.
        \end{tikzcd}
    \]
    As $\sigma\setminus\{j\}$ is a simplex,
    $B_v^{\sigma\setminus\{j\}}$ is contractible. Thus
    $p\circ i$ is null homotopic and there is a lift
    $\widetilde{i}\colon B_v^{\partial\sigma}\longrightarrow G$
    such that $q\circ\widetilde{i}\simeq i$. As
    $r\circ q\circ\widetilde{i}\simeq r\circ i\simeq 1$,
    the composite $r\circ q$ is a left homotopy inverse of
    $\widetilde{i}$. This proves part (c).
\end{proof}

We next compare the quotients in Lemma~\ref{DeletionPoincareSeries}
for $K$ and a full subcomplex $L$ containing $v$. The projection
onto $L$ induces a map $B_v^K\longrightarrow B_v^L$ with a right
homotopy inverse. By Lemma~\ref{MissingFaceRetraction}, a minimal
missing face of $K$ containing $v$ but not contained in the vertex
set of $L$ gives rise to a homotopy retract of $B_v^K$ whose map
into $B_v^L$ is null homotopic. We use this to obtain a lower
bound on the coefficients of the difference of the two quotients.

\begin{lemma}\label{DeletionSeriesDifference}
    Let $K$ be a simplicial complex on $[m]$
    and let $Y_1,\ldots,Y_m$ be pointed, path-connected
    CW-complexes of rational finite type. Let $L$ be a full
    subcomplex of $K$ containing a vertex $v$. Then the power
    series
    \begin{equation}\label{DeletionSeriesDifferenceEq}
        \frac{P_{\Omega\cyy^{L\setminus v}}(t)}
        {P_{\Omega\cyy^L}(t)}
        -
        \frac{P_{\Omega\cyy^{K\setminus v}}(t)}
        {P_{\Omega\cyy^K}(t)}
    \end{equation}
    has non-negative coefficients. Moreover, if $\sigma$ is
    a minimal missing face of $K$ containing $v$ which is
    not contained in the vertex set of $L$, then the coefficients
    of~(\ref{DeletionSeriesDifferenceEq}) are bounded below by
    the corresponding coefficients of
    \[
        t^{|\sigma|-2}\prod_{i\in\sigma}
        \widetilde{P}_{Y_i}(t).
    \]
\end{lemma}

\begin{proof}
    Applying Lemma~\ref{DeletionPoincareSeries} to $K$ and
    $L$, in each case deleting the vertex $v$, we obtain that
    \begin{equation}\label{DeletionSeriesDifferenceFibre}
        \frac{P_{\Omega\cyy^{L\setminus v}}(t)}{P_{\Omega\cyy^L}(t)}
        -\frac{P_{\Omega\cyy^{K\setminus v}}(t)}{P_{\Omega\cyy^K}(t)}
        =\widetilde{P}_{Y_v}(t)\bigl(\widetilde{P}_{B_v^K}(t)-\widetilde{P}_{B_v^L}(t)\bigr).
    \end{equation}
    By Lemma~\ref{MissingFaceRetraction} (b), the map $r_L\colon B_v^K\longrightarrow B_v^L$
    induced by the projection onto the coordinates indexed by
    the vertex set of $L$ has a right homotopy inverse. Thus the
    induced map
    \[
        (r_L)_*\colon\widetilde{H}_*(B_v^K;\mathbb{Q})
        \longrightarrow\widetilde{H}_*(B_v^L;\mathbb{Q})
    \]
    is a split surjection. Therefore
    $\widetilde{P}_{B_v^K}(t)-\widetilde{P}_{B_v^L}(t)$ is the
    Poincar\'e series of $\ker((r_L)_*)$ and so has non-negative
    coefficients. By~(\ref{DeletionSeriesDifferenceFibre}), the
    same is true of the coefficients of~(\ref{DeletionSeriesDifferenceEq}).

    Now suppose that $\sigma$ is a minimal missing face of $K$
    containing $v$ which is not contained in the vertex set of $L$.
    Choose a vertex $j$ of $\sigma$ which is not a vertex of $L$.
    Then $r_L$ factors, up to homotopy, through the map
    $p\colon B_v^K\longrightarrow B_v^{K\setminus j}$ induced
    by the projection away from $j$. By
    Lemma~\ref{MissingFaceRetraction} (b) and (c), the map $i=i_{\partial\sigma}\colon B_v^{\partial\sigma}\longrightarrow B_v^K$
    has a left homotopy inverse and $p\circ i$ is null homotopic.
    Hence $r_L\circ i$ is null homotopic. Thus the induced map
    \[
        i_*\colon\widetilde{H}_*(B_v^{\partial\sigma};\mathbb{Q})
        \longrightarrow\widetilde{H}_*(B_v^K;\mathbb{Q})
    \]
    is an injection with image contained in $\ker((r_L)_*)$.
    Consequently, the coefficients of
    $\widetilde{P}_{B_v^K}(t)-\widetilde{P}_{B_v^L}(t)$ are bounded
    below by the corresponding coefficients of
    $\widetilde{P}_{B_v^{\partial\sigma}}(t)$.

    By Lemma~\ref{MissingFaceRetraction} (a), there are
    homotopy equivalences
    \[
        B_v^{\partial\sigma}\simeq
        \mathop{*}_{i\in\sigma\setminus\{v\}}Y_i
        \simeq
        \Sigma^{|\sigma|-2}
        \bigwedge_{i\in\sigma\setminus\{v\}}Y_i.
    \]
    Therefore, by the reduced K\"unneth theorem,
    \[
        \widetilde{P}_{B_v^{\partial\sigma}}(t)
        =
        t^{|\sigma|-2}
        \prod_{i\in\sigma\setminus\{v\}}
        \widetilde{P}_{Y_i}(t).
    \]
    Together with~(\ref{DeletionSeriesDifferenceFibre}), this
    gives the asserted lower bound.
\end{proof}

We now combine Lemmas~\ref{DivergenceAtRadius} and
\ref{DeletionSeriesDifference} to establish~(\ref{StrictLogIndex}).

\begin{proposition}\label{StrictLogIndexProposition}
    Let $K$ be a join indecomposable simplicial complex on $[m]$
    and let $Y_1,\ldots,Y_m$ be pointed,
    path-connected CW-complexes of rational finite type.
    Suppose that for $1\leq i\leq m$, the series
    $\widetilde{P}_{Y_i}(t)$ is non-zero and has radius of
    convergence at least $1$. If
    \[
        0<\mathrm{logind}(\pi_*(\cyy^K))<\infty,
    \]
    then for every vertex $v$ of $K$,
    \[
        \mathrm{logind}(\pi_*(\cyy^{K\setminus v}))<\mathrm{logind}(\pi_*(\cyy^K)).
    \]
\end{proposition}

\begin{proof}
    For a full subcomplex $L$ of $K$, let $\rho_L$ be the radius
    of convergence of $P_{\Omega\cyy^L}(t)$. By
    assumption and Lemmas~\ref{LogIndexRadius} and~\ref{LogIndices},
    $\rho_K\in(0,1)$. Choose a full subcomplex $L$ of $K$, minimal
    with respect to inclusion, such that $\rho_L=\rho_K$.
    Note that $L$ is non-empty since $\rho_K<1$.

    For any vertex $v$ of $L$, as $\cyy^{L\setminus v}$ is a
    retract of $\cyy^L$, $\rho_{L\setminus v}\geq\rho_L$.
    By the minimality of $L$, this inequality is strict. Thus
    $P_{\Omega\cyy^{L\setminus v}}(t)$ converges at $\rho_L$ and,
    by Lemma~\ref{DivergenceAtRadius},
    $P_{\Omega\cyy^L}(t)$ diverges at $\rho_L$. Therefore
    \begin{equation}\label{MinimalSubcomplexLimit}
        \lim_{t\to\rho_K^-}
        \frac{P_{\Omega\cyy^{L\setminus v}}(t)}
        {P_{\Omega\cyy^L}(t)}=0.
    \end{equation}

    Suppose for a contradiction that $L$ is a proper full
    subcomplex of $K$. Let $I$ be the vertex set of $L$ and let
    $J=[m]\setminus I$. As $K$ is join indecomposable, there is
    a minimal missing face $\sigma$ of $K$ which intersects both
    $I$ and $J$. Otherwise every minimal missing face of $K$
    would be contained in either $I$ or $J$, implying that
    $K=K_I*K_J$. Choose a vertex $v\in\sigma\cap I$.

    Let $N$ be a full subcomplex of $K$. By Theorem~\ref{PPSeries},
    $1/P_{\Omega\cyy^N}(t)$ is analytic for $|t|<1$. As $\cyy^N$
    is a retract of $\cyy^K$, $P_{\Omega\cyy^N}(t)$ converges for
    $|t|<\rho_K$. Thus both quotients in~(\ref{DeletionSeriesDifferenceEq})
    converge for $|t|<\rho_K$. As $\sigma$ contains $v$ and is not contained in $I$, by Lemma~\ref{DeletionSeriesDifference} we obtain that
    \[
        \frac{P_{\Omega\cyy^{L\setminus v}}(t)}
        {P_{\Omega\cyy^L}(t)}
        -\frac{P_{\Omega\cyy^{K\setminus v}}(t)}
        {P_{\Omega\cyy^K}(t)}
        \geq t^{|\sigma|-2}\prod_{i\in\sigma}
        \widetilde{P}_{Y_i}(t).
    \]
    As $P_{\Omega\cyy^{K\setminus v}}(t)/P_{\Omega\cyy^K}(t)>0$
    for $0<t<\rho_K$, we obtain that
    \[
        \frac{P_{\Omega\cyy^{L\setminus v}}(t)}
        {P_{\Omega\cyy^L}(t)}
        \geq t^{|\sigma|-2}\prod_{i\in\sigma}
        \widetilde{P}_{Y_i}(t).
    \]
    As each $\widetilde{P}_{Y_i}(t)$ is a non-zero power series
    with non-negative coefficients and radius of convergence at
    least $1$, the right-hand side converges to a positive number
    as $t\to\rho_K^-$. This contradicts
    (\ref{MinimalSubcomplexLimit}).

    Hence $L=K$. The minimality of $L$ now implies that
    $\rho_K<\rho_{K\setminus v}$ for every vertex $v$ of $K$.
    The proposition follows from Lemmas~\ref{LogIndexRadius} and~\ref{LogIndices}.
\end{proof}

We use Proposition~\ref{StrictLogIndexProposition} together with
Theorem~\ref{FHTFibration} to establish good exponential growth
for the free loop spaces of polyhedral products of the form
$\cyy^K$.

\begin{theorem}\label{ConeTheorem}
    Let $K$ be a simplicial complex on $[m]$
    and let $Y_1,\ldots,Y_m$ be pointed, path-connected
    CW-complexes of rational finite type. Suppose that for
    $1\leq i\leq m$, the series $\widetilde{P}_{Y_i}(t)$ is
    non-zero and has radius of convergence at least $1$. If
    \[
        0<\mathrm{logind}(\pi_*(\cyy^K))<\infty,
    \]
    then $\mathcal{L}\cyy^K$ has good exponential growth.
\end{theorem}

\begin{proof}
    Suppose that $K=K_1*K_2$. By Lemma~\ref{LogIndexJoin}, without loss of generality,
    \[
        \mathrm{logind}(\pi_*(\cyy^{K_1}))=\mathrm{logind}(\pi_*(\cyy^K)).
    \]
    By Corollary~\ref{GoodGrowthJoin}, it suffices to show that
    $\mathcal{L}\cyy^{K_1}$ has good exponential growth. Iterating,
    we may assume that $K$ is join indecomposable.

    Let $v$ be a vertex of $K$. By Proposition~\ref{StrictLogIndexProposition},
    \[
        \mathrm{logind}(\pi_*(\cyy^{K\setminus v}))<\mathrm{logind}(\pi_*(\cyy^K)).
    \]
    By Proposition~\ref{VertexFibration}, there is a homotopy fibration
    \[
        B_v^K*Y_v\longrightarrow\cyy^K\longrightarrow\cyy^{K\setminus v},
    \]
    which splits after looping. By Lemma~\ref{LogIndexProducts} (a)
    and the strict inequality above,
    \[
        \mathrm{logind}(\pi_*(B_v^K*Y_v))=\mathrm{logind}(\pi_*(\cyy^K))\in(0,\infty).
    \]
    As $B_v^K*Y_v\simeq\Sigma(B_v^K\wedge Y_v)$ is a simply
    connected suspension, it is rationally homotopy equivalent to
    a wedge of simply connected spheres. By Lemma~\ref{LogIndices} (b)
    and Theorem~\ref{FHTWedge}, $\mathcal{L}(B_v^K*Y_v)$ has good
    exponential growth. Therefore, by Theorem~\ref{FHTFibration},
    $\mathcal{L}\cyy^K$ has good exponential growth.
\end{proof}

We are now in a position to prove Theorem~\ref{MainTheorem}.

\begin{proof}[Proof of Theorem~\ref{MainTheorem}]
    For $1\leq i\leq m$, let $Y_i$ be the homotopy fibre of
    the inclusion $A_i\longrightarrow X_i$. By
    Proposition~\ref{ReductionToCone}, it suffices to show
    that $\mathcal{L}\cyy^K$ has good exponential growth.
    By hypothesis, $\widetilde{P}_{Y_i}(t)$ is non-zero for
    $1\leq i\leq m$. We verify that the remaining hypotheses
    of Theorem~\ref{ConeTheorem} are satisfied.

    As each $X_i$ is rationally elliptic, by Lemmas~\ref{LogIndexRadius}
    and~\ref{LogIndices} (a), $P_{\Omega X_i}(t)$ has radius of convergence at least $1$.
    By \cite[Theorem 2.3]{HST}, there is a homotopy equivalence
    \[
        \Omega\uxa^K\simeq\Omega\cyy^K\times
        \prod_{i=1}^m\Omega X_i.
    \]
    As each $X_i$ is rationally elliptic, taking rational homotopy
    groups and applying Lemma~\ref{LogIndexProducts} (a) gives
    \[
        \mathrm{logind}(\pi_*(\cyy^K))=\mathrm{logind}(\pi_*(\uxa^K))\in(0,\infty).
    \]

    It remains to show that $\widetilde{P}_{Y_i}(t)$ has radius
    of convergence at least $1$ for $1\leq i\leq m$. As $Y_i$
    is the homotopy fibre of the inclusion $A_i\longrightarrow X_i$,
    there is a homotopy fibration
    \[
        \Omega X_i\longrightarrow Y_i\longrightarrow A_i.
    \]
    The Serre spectral sequence gives
    \[
        \dim H_n(Y_i;\mathbb{Q})\leq
        \sum_{p+q=n}\dim H_p(A_i;\mathbb{Q})
        \dim H_q(\Omega X_i;\mathbb{Q})
    \]
    for $n\geq 0$. As $P_{A_i}(t)$ and
    $P_{\Omega X_i}(t)$ both have radius of convergence at least $1$,
    the reduced Poincar\'e series $\widetilde{P}_{Y_i}(t)$ also
    has radius of convergence at least $1$.
    Hence by Theorem~\ref{ConeTheorem}, $\mathcal{L}\cyy^K$
    has good exponential growth, as required.
\end{proof}

\section{Applications to moment-angle and quasitoric manifolds}\label{sec:applications}

In this section we apply Theorem~\ref{MainTheorem} to
moment-angle complexes and their partial quotients, and use this
to obtain information about the growth of the number of closed
geodesics when these spaces are smooth manifolds.

Recall that the moment-angle complex associated with a
simplicial complex $K$ on $[m]$ is the
polyhedral product $\zk=(D^2,S^1)^K$. The action of $S^1$
on $D^2$ by complex multiplication determines a coordinatewise
action of $T^m$ on $\zk$. If $T^r$ is a subtorus of $T^m$
which acts freely on $\zk$, the quotient $\zk/T^r$ is
referred to as a \emph{partial quotient} of $\zk$.

We first relate good exponential growth of the free loop
space of a moment-angle complex to that of a partial quotient.

\begin{proposition}\label{GoodGrowthPartialQuotient}
    Let $K$ be a simplicial complex on $[m]$
    and let $T^r$ be a subtorus of $T^m$ which acts freely on
    $\zk$. Then the following hold:
    \begin{enumerate}[label=(\alph*)]
        \item $\zk$ is rationally hyperbolic if and only if
        $\zk/T^r$ is rationally hyperbolic;
        \item if $\zk$ is rationally hyperbolic then
        \[
            \mathrm{logind}(\pi_*(\zk))=\mathrm{logind}(\pi_*(\zk/T^r));
        \]
        \item if $\zk$ is rationally hyperbolic then
        $\mathcal{L}\zk$ has good exponential growth if and
        only if $\mathcal{L}(\zk/T^r)$ has good exponential
        growth. In this case,
        \[
            \mathrm{logind}(H_*(\mathcal{L}\zk;\mathbb{Q}))
            =
            \mathrm{logind}(H_*(\mathcal{L}(\zk/T^r);
            \mathbb{Q})).
        \]
    \end{enumerate}
\end{proposition}

\begin{proof}
    As $T^r$ acts freely on $\zk$, there is a homotopy
    fibration
    \[
        \zk\longrightarrow\zk/T^r\longrightarrow BT^r.
    \]
    By \cite[Proposition 4.3.5 (a)]{BP}, $\zk$ is $2$-connected. As $\zk$
    and $BT^r$ are simply connected, so is $\zk/T^r$. Since $\pi_n(BT^r)=0$ for $n\neq 2$, the
    long exact sequence of homotopy groups for the homotopy
    fibration implies that
    $\pi_n(\zk)\cong\pi_n(\zk/T^r)$ for $n\geq 3$.
    In particular, $\pi_*(\zk)\otimes\mathbb{Q}$ is infinite
    dimensional if and only if
    $\pi_*(\zk/T^r)\otimes\mathbb{Q}$ is infinite dimensional,
    proving part (a).

    If $\zk$ is rationally hyperbolic, by Lemma~\ref{LogIndices} (c)
    and the isomorphism of homotopy groups in degrees at least three,
    \[
        0<\mathrm{logind}(\pi_*(\zk))=\mathrm{logind}(\pi_*(\zk/T^r))<\infty.
    \]
    This proves part (b).

    As $\mathrm{logind}(\pi_*(BT^r))=-\infty$, this log index is
    strictly less than that of $\pi_*(\zk/T^r)$. Part (c) follows from
    Theorem~\ref{FHTFibration}.
\end{proof}

Together, Theorem~\ref{MainTheorem},
Lemmas~\ref{LogIndexRadius} and~\ref{LogIndices}, and
Proposition~\ref{GoodGrowthPartialQuotient} imply the following.

\begin{corollary}\label{GoodGrowthMomentAngleQuotient}
    Let $K$ be a simplicial complex on $[m]$
    such that $\zk$ is rationally hyperbolic and let $T^r$
    be a subtorus of $T^m$ which acts freely on $\zk$.
    Then $\mathcal{L}\zk$ and $\mathcal{L}(\zk/T^r)$ have
    good exponential growth and
    \[
        \mathrm{logind}(H_*(\mathcal{L}\zk;\mathbb{Q}))
        =
        \mathrm{logind}(H_*(\mathcal{L}(\zk/T^r);\mathbb{Q}))
        =
        -\log(\rho_K),
    \]
    where $\rho_K$ is the radius of convergence of
    $P_{\Omega\zk}(t)$. $\qqed$
\end{corollary}

We now specialise to the case where $K$ is a polytopal
$(n-1)$-sphere, that is, $K$ is the boundary of a
simplicial $n$-polytope. In this case $\zk$ is an
$(m+n)$-dimensional closed smooth manifold \cite{BP,P},
referred to as a \emph{moment-angle manifold}. Moreover,
the $T^m$-action on $\zk$ is smooth with respect to this smooth
structure \cite{BP,P}, so any partial quotient of $\zk$ admits a
smooth structure. Closely related to moment-angle manifolds are
quasitoric manifolds. A \emph{quasitoric manifold} is a closed
$2n$-dimensional manifold with a locally standard $T^n$-action whose
orbit space is a simple $n$-polytope $P$. By
 \cite[Propositions 7.3.6 and 7.3.12]{BP}, such a manifold can be realised,
up to weakly equivariant homeomorphism, as a partial quotient $\zk/T^{m-n}$,
where $K$ is the boundary of the polytope dual to $P$.

To study the growth of the number of closed geodesics on
moment-angle manifolds and their partial quotients, we introduce some notation. Let $(M,g)$ be a simply connected closed Riemannian manifold
and let $N_g(t)$ denote the number of geometrically distinct
closed geodesics on $M$ of length at most $t$. The following
result is due to Gromov \cite{G} and Ballmann and Ziller
\cite{BZ} (see also \cite[Theorem 1.1]{FHT2}).

\begin{theorem}\label{GeodesicEstimate}
    For a generic Riemannian metric $g$ on $M$ there are
    constants $C_g,\beta_g>0$ such that
    \[
        N_g(t)\geq C_g\max_{i\leq\beta_gt}
        \dim H_i(\mathcal{L}M;\mathbb{Q})
    \]
    for all sufficiently large $t$. $\qqed$
\end{theorem}

When $\mathcal{L}M$ has good exponential growth,
Theorem~\ref{GeodesicEstimate} gives a lower bound on
the exponential growth rate of $N_g(t)$ in terms of
the log index of the rational homotopy groups of $M$.

\begin{corollary}\label{GeodesicLogIndex}
    Let $M$ be a simply connected closed smooth manifold
    such that $\mathcal{L}M$ has good exponential growth.
    Then for a generic Riemannian metric $g$ on $M$ there
    is a constant $\beta_g>0$ such that
    \[
        \liminf_{t\to\infty}\frac{\log N_g(t)}{t}
        \geq
        \beta_g\mathrm{logind}(\pi_*(M)).
    \]
\end{corollary}

\begin{proof}
    Let $\alpha=\mathrm{logind}(\pi_*(M))$. By Lemma~\ref{LogIndices} (b),
    $\alpha=\mathrm{logind}(H_*(\Omega M;\mathbb{Q}))$.
    As $\mathcal{L}M$ has good exponential growth, for any
    $\lambda>1$ there is an increasing sequence of integers
    $\{n_i\}_{i\geq 1}$ such that $n_{i+1}<\lambda n_i$ and
    \[
        \lim_{i\to\infty}
        \frac{\log(\dim H_{n_i}(\mathcal{L}M;\mathbb{Q}))}
        {n_i}=\alpha.
    \]
    For $t$ sufficiently large, choose $i$ such that
    $n_i\leq\beta_gt<n_{i+1}$. As $n_{i+1}<\lambda n_i$,
    we obtain that $n_i/t>\beta_g/\lambda$.
    Thus, by Theorem~\ref{GeodesicEstimate},
    \[
        \liminf_{t\to\infty}\frac{\log N_g(t)}{t}
        \geq
        \frac{\beta_g\alpha}{\lambda}.
    \]
    As $\lambda>1$ was arbitrary, we obtain the asserted
    inequality.
\end{proof}

To apply Corollary~\ref{GeodesicLogIndex} to moment-angle
manifolds and their partial quotients, we recall the following
special case of \cite[Theorem 1.1 (a)]{HST}.

\begin{lemma}\label{HyperbolicMomentAngle}
    Let $K$ be a polytopal sphere. Then $\zk$ is rationally
    hyperbolic if and only if $K$ is not a join of boundaries
    of simplices. $\qqed$
\end{lemma}

Combining Lemma~\ref{HyperbolicMomentAngle} and
Corollaries~\ref{GoodGrowthMomentAngleQuotient}
and~\ref{GeodesicLogIndex}, we obtain the following.

\begin{theorem}\label{GeodesicMomentAngle}
    Let $K$ be a polytopal sphere on $[m]$ which is not
    a join of boundaries of simplices. Let $M$ be either $\zk$
    or a partial quotient of $\zk$ and let $\rho_K$ be the radius
    of convergence of $P_{\Omega\zk}(t)$. Then $\mathcal{L}M$ has good
    exponential growth and
    \[
        \mathrm{logind}(H_*(\mathcal{L}M;\mathbb{Q}))
        =-\log(\rho_K).
    \]
    Moreover, for a generic Riemannian metric $g$ on $M$
    there is a constant $\beta_g>0$ such that
    \[
        \liminf_{t\to\infty}\frac{\log N_g(t)}{t}
        \geq-\beta_g\log(\rho_K).
    \]
\end{theorem}

\begin{proof}
    By Lemma~\ref{HyperbolicMomentAngle}, $\zk$ is rationally
    hyperbolic. Thus, by Corollary~\ref{GoodGrowthMomentAngleQuotient} and
    Lemma~\ref{LogIndices} (b),
    $\mathcal{L}M$ has good exponential growth and
    \[
        \mathrm{logind}(\pi_*(M))=\mathrm{logind}(H_*(\mathcal{L}M;\mathbb{Q}))=-\log(\rho_K).
    \]
    The asserted inequality therefore follows from
    Corollary~\ref{GeodesicLogIndex}.
\end{proof}

In particular, Theorem~\ref{GeodesicMomentAngle} applies to
rationally hyperbolic quasitoric manifolds. As
$\widetilde{P}_{S^1}(t)=t$, Theorem~\ref{PPSeries} gives
\[
    \frac{1}{P_{\Omega\zk}(t)}=
    \sum_{J\subseteq[m]}Q_{K_J,\mathbb Q}(t)t^{|J|}.
\]
By Lemma~\ref{DivergenceAtRadius}, if $\zk$ is rationally
hyperbolic then $\rho_K$ is the smallest positive zero of this polynomial. We calculate $\rho_K$ explicitly when $K$ is a triangulation
of $S^1$ or a flag triangulation of $S^2$. Every triangulation of $S^1$ on $[m]$ is the boundary
of an $m$-gon, and is flag if and only if $m\geq 4$. By Steinitz's theorem (see \cite[Theorem 4.1]{Z}),
every triangulation of $S^2$ is also polytopal.

\begin{theorem}\label{GeodesicLowDimensional}
    Let $K$ be a flag triangulation of $S^d$ on $[m]$,
    where $d\in\{1,2\}$, and suppose that $K$ is not a join
    of boundaries of simplices. Let $M$ be either $\zk$ or a
    partial quotient of $\zk$. Then for a generic Riemannian
    metric $g$ on $M$ there is a constant $\beta_g>0$ such that
    \[
        \liminf_{t\to\infty}\frac{\log N_g(t)}{t}
        \geq \beta_g\log\left(
            \frac{m-2d+\sqrt{(m-2d)^2-4}}{2}
        \right).
    \]
\end{theorem}

\begin{proof}
    As $K$ is a flag complex, by Theorem~\ref{PPSeries}, there is
    an equality
    \[
        \frac{1}{P_{\Omega\zk}(t)}=
        \sum_{J\subseteq[m]}(1-\chi(K_J))t^{|J|}.
    \]
    Observe that $1-\chi(K_J)=\sum_{\sigma\in K_J}(-1)^{|\sigma|}$,
    where the sum includes the empty simplex. Interchanging the order
    of summation, we obtain that \begin{align*}
        \frac{1}{P_{\Omega\zk}(t)}
        &=\sum_{J\subseteq[m]}\sum_{\sigma\in K_J}(-1)^{|\sigma|}t^{|J|}
        =\sum_{\sigma\in K}(-1)^{|\sigma|}
          \sum_{\sigma\subseteq J\subseteq[m]}t^{|J|}\\
        &=\sum_{\sigma\in K}(-t)^{|\sigma|}(1+t)^{m-|\sigma|}.
    \end{align*}
    First suppose that $d=1$. As $K$ has $m$ vertices and $m$ edges, \[
        \frac{1}{P_{\Omega\zk}(t)}=(1+t)^{m-2}\big((1+t)^2-mt(1+t)+mt^2\big)
        =(1+t)^{m-2}(1-(m-2)t+t^2).
    \]
     Now suppose that $d=2$. As $K$ triangulates $S^2$ and has $m$
    vertices, by Euler's formula and the fact that every edge is in exactly
    two two-dimensional simplices, it has $3m-6$ edges and $2m-4$
    two-dimensional simplices.
    Thus
     \[
        \frac{1}{P_{\Omega\zk}(t)}=(1+t)^{m-3}(1-t)(1-(m-4)t+t^2).
    \]
    By Lemma~\ref{HyperbolicMomentAngle}, $\zk$ is rationally
    hyperbolic, so $\rho_K\in(0,1)$. By
    Lemma~\ref{DivergenceAtRadius}, the reciprocal of
    $P_{\Omega\zk}(t)$ vanishes at $\rho_K$ and has no zero on
    $[0,\rho_K)$. In either case, $\rho_K$ is therefore the
    smallest positive root of $1-(m-2d)t+t^2$. As the product of
    the two roots is $1$, we obtain that
    \[
        -\log(\rho_K)=\log\left(
          \frac{m-2d+\sqrt{(m-2d)^2-4}}{2}\right).
    \]
    The theorem now follows from Theorem~\ref{GeodesicMomentAngle}.
\end{proof}

If $M$ is a quasitoric manifold, the lower bound in
Theorem~\ref{GeodesicLowDimensional} can be expressed in terms of
its second Betti number $b_2(M)$.

\begin{corollary}\label{GeodesicQuasitoric}
    Let $M$ be a rationally hyperbolic quasitoric manifold of
    dimension $2n$, where $n\in\{2,3\}$. If $n=3$, suppose
    further that the boundary of the polytope dual to the orbit
    polytope of $M$ is flag. Then for a generic Riemannian metric
    $g$ on $M$ there is a constant $\beta_g>0$ such that
    \[
        \liminf_{t\to\infty}\frac{\log N_g(t)}{t}
        \geq \beta_g\log\left(
          \frac{b_2(M)+2-n+\sqrt{(b_2(M)+2-n)^2-4}}{2}
        \right).
    \]
\end{corollary}

\begin{proof}
     By \cite[Propositions 7.3.6 and 7.3.12]{BP}, $M$ is weakly equivariantly
    homeomorphic to a partial quotient $\zk/T^{m-n}$, where $K$ is a
    polytopal $(n-1)$-sphere on $[m]$.
    By Proposition~\ref{GoodGrowthPartialQuotient} (a)
    and Lemma~\ref{HyperbolicMomentAngle}, $K$ is not a join of
    boundaries of simplices. If $n=2$ then $m\geq 5$, so $K$ is flag.
    If $n=3$ then $K$ is flag by hypothesis.

    As $\zk$ is $2$-connected, the long exact sequence of homotopy
    groups for the homotopy fibration $\zk\longrightarrow M
    \longrightarrow BT^{m-n}$ implies that $\pi_2(M)\cong\mathbb{Z}^{m-n}$.
    By the Hurewicz theorem, $b_2(M)=m-n$. The corollary follows from
    Theorem~\ref{GeodesicLowDimensional} by substituting
    $m=b_2(M)+n$ and $d=n-1$.
\end{proof}

\begin{remark}
    Let $K$ be a triangulation of $S^1$ on $[m]$, where $m\geq 5$.
    By a result of McGavran \cite{M} (see also \cite[Example 4.3]{T}),
    there is a diffeomorphism
    \[
        \zk\cong\mathop{\#}_{k=3}^{m-1}
        (S^k\times S^{m+2-k})^{\#(k-2)\binom{m-2}{k-1}},
    \]
    where $(S^a\times S^b)^{\#\ell}$ denotes the connected sum of
    $\ell$ copies of $S^a\times S^b$. In this case, that
    $\mathcal{L}\zk$ has good exponential growth also follows from
    F\'elix, Halperin and Thomas \cite[Theorem 1.4]{FHT2} (see also \cite[Theorem 4.4]{HT}).
    Moreover, Basu and Basu \cite[Corollary 5.9]{BB2} established
    exponential lower growth for the number of geometrically distinct
    closed geodesics on rationally hyperbolic connected sums of sphere
    products with a generic metric. They also established exponential
    lower growth for simply connected closed smooth $4$-manifolds
    with second Betti number at least three \cite{BB1}. In these
    cases Theorem~\ref{GeodesicLowDimensional} and
    Corollary~\ref{GeodesicQuasitoric} recover the known growth
    conclusions for polygonal moment-angle manifolds and
    $4$-dimensional quasitoric manifolds, respectively, and express
    a lower bound for the exponential rate directly in terms of $m$
    or $b_2(M)$.
\end{remark}

\bibliographystyle{amsalpha}

\end{document}